\documentclass[a4paper,11pt]{article}
\usepackage{graphicx}
\usepackage{amssymb}
\usepackage{amsthm}
\usepackage{amsfonts}
\usepackage{amsmath}
\usepackage{hyperref}
\usepackage{xcolor}

\title{On a special class of Pair-Selecting Sequences}
\author{Chris J Mitchell and Peter R Wild}
\date{5th December 2026}
\theoremstyle{plain}
\newtheorem{lemma}{Lemma}[section]
\newtheorem{theorem}[lemma]{Theorem}
\newtheorem{corollary}[lemma]{Corollary}

\theoremstyle{definition}
\newtheorem{definition}{Definition}[section]
\newtheorem{construction}{Construction}[section]

\theoremstyle{remark}
\newtheorem{remark}{Remark}[section]

\begin{document}

\maketitle

\begin{abstract}
Pair-selecting sequences of span $n$ are periodic sequences of elements from $\mathbb{Z}_k$ for
some $k$ with the property that no $n$-tuple occurs more than once in a period and if an $n$-tuple
does occur then its image under an involution on $(\mathbb{Z}_k)^n$ does not. They are a special
type of cut-down de Bruijn sequence, and we establish a simple upper bound on the period of such a
sequence. We then go on to examine a special class of such sequences, namely those for which the
involution on $(\mathbb{Z}_k)^n$ derives from an involution on $\mathbb{Z}_k$. We show that the
simple upper bound for these sequences cannot always be met; we further show how to construct such
sequences with the largest possible period for all $n\geq2$ and $k\geq2$.
\end{abstract}

\section{Introduction} \label{section:introduction}

The main focus of this paper is a special class of infinite periodic sequences with elements from
$\mathbb{Z}_k$, for some $k\geq2$ --- which we refer to as $k$-ary sequences. We are concerned with
$n$-tuples (or \emph{factors}), i.e.\ ordered strings of $n$ symbols, that are equal to $n$
consecutive symbols from a sequence.  We refer to an $n$-tuple \emph{occurring} in a sequence if
the $n$-tuple equals $n$ consecutive symbols occurring somewhere in the sequence; analogously we
refer to a sequence \emph{containing} an $n$-tuple if that $n$-tuple occurs somewhere in the
sequence.  For a sequence $S = (s_i)$ and $n\geq1$ we write $\mathbf{s}_n(i) =
(s_i,s_{i+1},\ldots,s_{i+n-1})$, for the $n$-tuple corresponding to a substring or factor of $n$
consecutive symbols occurring in the sequence at positions $i,i+1,\ldots,i+n-1$.

If a sequence $S=(s_i)$ has period $m$ then we represent the sequence as $[s_0,s_1,\dots,s_{m-1}]$,
i.e.\ a single period of the sequence contained in square brackets.  In much of the literature
$[s_0,s_1,\dots,s_{m-1}]$ is described as a \emph{cycle}. When a symbol is repeated in several
consecutive places we sometimes use the shorthand notation $x^i$ to mean $i$ consecutive symbols
equal to $x$. So, for example, $[x,x,x,y,y,z,w,w,w]$ may be written $[x^3y^2zw^3]$.

We can make the following definitions.

\begin{definition}[\cite{Alhakim24a}]
A $k$-ary \emph{$n$-window sequence $S = (s_i)$} is a periodic sequence of elements from
$\mathbb{Z}_k$ ($k>1$, $n>1$) with the property that no $n$-tuple occurs more than once in a period
of the sequence, i.e.\ with the property that if $\mathbf{s}_n(i) = \mathbf{s}_n(j)$ for some
$i,j$, then $i \equiv j \pmod m$ where $m$ is the period of the sequence.
\end{definition}

\begin{remark}
An $n$-window sequence is also known as a cut-down de Bruijn Sequence --- see, for example, Jackson
et al.\ \cite[Problem 477]{Jackson09} and Cameron et al.\ \cite{Cameron25}.
\end{remark}

Note that the well-studied \emph{de Bruijn sequences} of span $n$ (see, for example, \cite[Section
7.2.1.1]{Knuth11}) are simply $n$-window sequences in which every possible $n$-tuple occurs exactly
once in a period.  Such sequences clearly have period $k^n$.

A $k$-ary $n$-window sequence $S = (s_i)$ may be represented by a circuit in the de Bruijn digraph,
$B_k(n-1)$, as we now discuss.

\begin{definition}
The order $n$ de Bruijn digraph, $B_k(n)$, ($k>1$, $n\geq1$), is a directed graph with $\mathbb{Z}^n_k$ as its vertex
set in which, for any two vertices $\textbf{x} = (x_0,x_1,\ldots,x_{n-1})$ and $\textbf{y} =
(y_0,y_1,\ldots,y_{n-1})$, the pair $(\textbf{x},\textbf{y})$ is an edge if and only if $y_i =x_{i+1}$ for every $i$ ($0\leq i< n-1$). We label such an edge with the $(n+1)$-tuple
$(x_0,x_1,\ldots,x_{n-1},y_{n-1})$.
\end{definition}

A sequence of at most $m$ consecutive $n$-tuples $\mathbf{s}_n(i) = (s_i,s_{i+1},\ldots,s_{i+n-1})$
of an $n$-window sequence of period $m$ corresponds to a path in $B_k(n-1)$ that traverses any edge
at most once, and conversely. Further, one period of such a sequence corresponds to a circuit
(closed path) without repeated edges.

Given a sequence $S=(s_i)$ with cycle $[s_0,s_1\ldots,s_{m-1}]$, a sequence $T$ with cycle
$[s_t,s_{t+1},\ldots,s_{t+m-1}]$ for some $t$ is called a \emph{shift} of $S$. Of course, $S$ is a
shift of $T$. If $S$ is an $n$-window sequence then $S$ and $T$ contain the same set of $n$-tuples
and yield the same circuit in the corresponding de Bruijn graph.

If two circuits of $B_k(n-1)$ share a common vertex then
their union, i.e.\ the subgraph whose edge set is the union of their respective edge sets, provides
a circuit obtained by the incoming edge of each circuit being followed by the outgoing edge of the
other circuit at this common vertex. If two circuits without repeated edges are edge-disjoint then
the resulting circuit corresponds to an $n$-window sequence of period the sum of their respective
periods. This technique is sometimes known as cycle joining.

\section{Pair-Selecting Sequences}

We start by defining the class of sequences that form the main focus of this note.  These were
first briefly introduced in \cite{Mitchell26c}.

\begin{definition}[\cite{Mitchell26c}]
Suppose $k\geq2$ and $n>1$.  Suppose $p$ is an involution acting on $(\mathbb{Z}_k)^n$, i.e.\ a
permutation satisfying $p^{-1}=p$ on the set of $k$-ary $n$-tuples. Then a $k$-ary
\emph{Pair-Selecting Sequence} (PSS) of span $n$ for the permutation $p$ is a $k$-ary cut-down de Bruijn
sequence of span $n$ with the property that if the $n$-tuple $\mathbf{a}$ occurs in the sequence
then $p(\mathbf{a})$ does not.
\end{definition}

\begin{remark}
A sequence of elements from $\mathbb{Z}_k$ with period $m$ for which the first $m$ symbols are
distinct may be considered to be a $1$-window sequence but it does not have a correspondence to a
circuit in a de Bruijn graph. Further, such a sequence may be considered to be a PSS of span $1$
if, for an involution $p$ of $\mathbb{Z}_k$, $p(a)$ does not occur in the sequence whenever $a \in
\mathbb{Z}_k$ does. We adopt this extended notion of a PSS when required.
\end{remark}

It is simple to see that orientable, negative orientable and negative avoiding sequences
\cite{Alhakim24a,Dai93,Mitchell26c} are all examples of PSSs for appropriate choices of $p$:
\begin{itemize}
\item for a negative avoiding sequence, $p$ is defined so that $p(\mathbf{a})=-\mathbf{a}$;
\item for an orientable sequence, $p$ is defined so that $p(\mathbf{a})=\mathbf{a}^R$;
\item for a negative orientable sequence, $p$ is defined so that $p(\mathbf{a})=-\mathbf{a}^R$,
    observing that, when $k=2$, negative orientable is the same as orientable;
\end{itemize}
where for any $n$-tuple $\mathbf{a}$, $\mathbf{a}^R$ denotes the $n$-tuple obtained by reversing
the order of its entries.  It should thus be clear that these three categories of sequence are
closely related in some sense, although, unlike the case for negative avoiding sequences, the
problem of determining the maximum possible period of orientable and negative orientable sequences
remains unresolved for all but small $n$ (see, for example, \cite{Mitchell26a}).

More generally, one might ask whether it is possible to obtain more general results on such
sequences applying for large classes of permutation $p$.  One obvious result is as follows.

\begin{lemma}[\cite{Mitchell26c}]  \label{lemma:PSS_trivial_bound}
Suppose $k\geq2$, $n\geq2$, $p$ is an involution on the set of $k$-ary $n$-tuples, and $S$ is a
$k$-ary span $n$ PSS for $p$.  Then if $f$ is the number of fixed points of $p$ then the period of
$S$ is at most $\frac{k^n-f}{2}$.
\end{lemma}

\begin{proof}
Clearly if $p(\mathbf{a})=\mathbf{a}$ then $\mathbf{a}$ cannot appear in $S$, and there are $f$
such $n$-tuples. Moreover, at most half of the remaining $k^n-f$ $n$-tuples can appear in $S$ and
the result follows.
\end{proof}

Of course, the bound of Lemma~\ref{lemma:PSS_trivial_bound} will not always be sharp, as is
demonstrated by orientable and negative orientable sequences for which smaller upper bounds can be
derived --- see, for example, \cite{Mitchell26,Mitchell26d}.

\section{A special case}

A special case of this question would be where the involution on the set of $n$-tuples derives from
an involution on the elements of $\mathbb{Z}_k$, as is the case for negative avoiding sequences. It
is interesting to ask whether the trivial upper bound on the period is always achievable in this
case.  That is, if $p$ is an involution on $K=\mathbb{Z}_k$, we are interested in the involution
$\bar{p}$ on the set of $k$-ary $n$-tuples defined so that
\[ \bar{p}(a_0,a_1,\dots,a_{n-1})=(p(a_0),p(a_1),\dots,p(a_{n-1})). \]
We extend this notion to sequences in the natural way, writing $\bar{p}(S)$ for a sequence
$S=(s_i)$ to mean the sequence $\bar{p}(S)=(p(s_i))$.

One example of a class of such sequences is provided by \emph{complement-free sequences}. Binary
sequences of this type were studied by Hartke~\cite{Hartke00} and the term complement-free was
introduced by Sawada et al.~\cite{Sawada11}.

\begin{definition}[Janik-Jones,~\cite{Janik-Jones26}]
Suppose $k\geq2$ and $n\geq2$.  A \emph{complement-free sequence} is an $n$-window sequence in
which, if an $n$-tuple $(a_0,a_1,\dots,a_{n-1})$ appears, then its \emph{complement}
$(k-1-a_0,k-1-a_1,\dots,k-1-a_{n-1})$ does not.
\end{definition}

Clearly, in the case the underlying involution on $\mathbb{Z}_k$ is the mapping $p:x\rightarrow
k-1-x$, where $p$ has $0$ or $1$ fixed points depending on whether $k$ is even or odd,
respectively. Janik-Jones~\cite{Janik-Jones26} establishes methods of construction for such
sequences, yielding sequences of period close to the trivial bound given immediately below.

\begin{lemma}[\cite{Mitchell26c}]  \label{lemma:PSSx_trivial_bound}
Suppose $k\geq2$, $n\geq2$, $p$ is an involution on $K=\mathbb{Z}_k$, and $S$ is a $k$-ary span $n$
PSS for $\bar{p}$ of period $m$.  Suppose $F\subseteq K$ is the set of fixed points of $p$, where
$f=|F|$. Then:
\begin{itemize}
\item[(i)] $k-f$ is even;
\item[(ii)] $m\leq\frac{k^n-f^n}{2}$.
\end{itemize}
\end{lemma}

\begin{proof}
(i) is immediate since the elements of $K-F$ form pairs of the form $(x,p(x))$. (ii) is an
immediate corollary of Lemma~\ref{lemma:PSS_trivial_bound} since $\bar{p}$ has $f^n$ fixed points.
\end{proof}

The class of pair-selecting sequences of span $n$ for which the involution on
$(\mathbb{Z}_k)^n$ derives from an involution on $\mathbb{Z}_k$ forms the main focus of the
remainder of this paper. As we show below, in some cases the bound of
Lemma~\ref{lemma:PSSx_trivial_bound} can be met for these sequences but in others it cannot.

\begin{remark}  \label{remark:key}
The following observation is trivial but important.  Suppose $p$ is an involution on the elements
of $\mathbb{Z}_k$ for some $k\geq2$, with $f$ fixed points (as always observing that $k-f$ must be
even).  Suppose also that there exists a $k$-ary span $n$ PSS for the involution $\bar{p}$ with
period $m$. Then, if $q$ is any involution on the elements of $\mathbb{Z}_k$ with $f$ fixed points
it is possible to construct a $k$-ary span $n$ PSS for the involution $\bar{q}$ also of period $m$.
This follows from a relabelling $\sigma$ of the symbols in $\mathbb{Z}_k$ which satisfies $q=\sigma
p\sigma^{-1}$, which exists since $p$ and $q$ have the same number of fixed points, and observing
that any relabelling of symbols gives an isomorphism of the de Bruijn graph. Further, if $R$ is any
set of size $k$ and $\sigma$ is a bijection between $R$ and $\mathbb{Z}_k$ then this technique of
relabelling provides a pair selecting $n$-window sequence on the set $R$ for an involution $q$ on $R$.
\end{remark}

The paper \cite{Mitchell26c} describes how to construct a $k$-ary span $n$ PSS for a particular
involution $\bar{p}$, derived from the involution $p:x\rightarrow -x$ (what is referred to
in~\cite{Mitchell26c} as a \emph{Negative Avoiding Sequence (NAS)}).  More formally, we have the
following definitions.

\begin{definition}  \label{definition:negative_tuple}
Suppose $k\geq3$ and $n\geq1$. If $\mathbf{a}=(a_0,a_1,\dots,a_{n-1})$ is a $k$-ary $n$-tuple, then
we define its negative in the obvious way, i.e.\
\[ -\mathbf{a}=(-a_0,-a_1,\dots,-a_{n-1}). \]
\end{definition}

\begin{definition}[Negative avoiding sequence (NAS), \cite{Mitchell26c}]  \label{definition:NAS}
Suppose $k\geq3$ and $n\geq 2$.  A $k$-ary \emph{Negative Avoiding Sequence (NAS)} of span $n$ is
an infinite periodic $n$-window sequence $S=(s_i)$, $i\geq0$ (i.e.\ a cut-down de Bruijn sequence),
with elements from $\mathbb{Z}_k$ with the property that if the $n$-tuple $\mathbf{a}$ occurs in
$S$, then $-\mathbf{a}$ does not occur in $S$. We refer to such a sequence as a
$\mathcal{NAS}_k(n)$.
\end{definition}

The involution underlying a $\mathcal{NAS}_k(n)$ has $f=1$ or $f=2$ fixed points, depending on
whether $k$ is odd or even, respectively. It is shown in \cite{Mitchell26c} that a
$\mathcal{NAS}_k(n)$ with period $(k^n-f^n)/2$ exists for every $k\geq3$ and $n\geq2$.  Since this
is the maximum possible period for a PSS (by Lemma~\ref{lemma:PSSx_trivial_bound}), by
Remark~\ref{remark:key} this means that regardless of the choice of involution $p$ on
$\mathbb{Z}_k$, a PSS of span $n$ for the involution $\bar{p}$ with maximal period exists as long
as $k\geq3$, $n\geq2$ and $p$ has 1 or 2 fixed points. In the remainder of this paper we extend
this result to arbitrary involutions $p$.

\begin{lemma} \label{lemma:reduce f}
Suppose $k\geq2$, $p$ is an involution on $K=\mathbb{Z}_k$ with $f$ fixed points, and $S$ is a
$k$-ary span $2$ PSS for $\bar{p}$ of period $m$ that contains at least one element of every
two-element orbit of $p$. Let $f'\geq f$ and suppose $p'$ is an involution on $K'=\mathbb{Z}_{k'}$
with $f'$ fixed points, where $k'=k+f'-f$. Then there exists a $k'$-ary span $2$ PSS for $\bar{p'}$
of period $m+(k-f)(f'-f)$.
\end{lemma}

\begin{proof}
Let $F'$ be the set of fixed points of $p'$ and let $F$ be a subset of $F'$ of size $f$. Let $p''$
be the involution $p'$ restricted to $K'-(F'-F)$. Then $p''$ has $f$ fixed points, namely those in
$F$. By Remark~\ref{remark:key} there is a span $2$ pair-selecting $2$-window sequence for
$\overline{p''}$ of period $m$ on $K'-(F'-F)$. Let $H_1$ be the subgraph of an isomorphic copy of
$B_{k'}(1)$ corresponding to this sequence. Let $R$ be a subset of $K'-F'$ containing exactly one
element of each of the orbits of $p''$ on $K'-F'$ of size $2$, ensuring that every chosen element
occurs in $H_1$. For $x \in R$ let $H_x$ be the subgraph of $B_{k'}(1)$ with edges $(x,g),(g,x)$
for $g \in (F'-F)$. Let $H$ be the union of $H_1$ and $H_x$, for $x \in R$. Then $H$ has
$m+(k-f)(f'-f)$ edges and is Eulerian as each of the subgraphs are Eulerian and their union is
strongly connected as $H_1$ shares a vertex with each $H_x$ (by the assumptions about $R$ and $S$).

Finally, we need to show that the PSS property holds. Observe that the images of $(x,g)$ and
$(g,x)$ under $\bar{p'}$ are $(p'(x),g)$ and $(g,p'(x))$, where $p'(x)\notin R$, so neither occur
in any $H_x$. Moreover, neither of $(p'(x),g)$ and $(g,p'(x))$ is in $H_1$ since $H_1$ contains no
vertices from $F'-F$. The image of an edge of $H_1$ also lies on $K'-(F'-F)$, so it is not in $H_1$
(which is derived from a PSS); it is also not in any $H_x$, because every edge of an $H_x$ involves
$F'-F$, and the result follows.
\end{proof}

\section{The binary alphabet case \texorpdfstring{($k=2$)}{(k=2)}}  \label{section:k2}

The simplest case of this is when $k=2$ and $p$ simply switches 0 to 1 and vice versa; in this case
there are no fixed points, i.e.\ $f=0$, and hence a maximal sequence has period $2^{n-1}$.
If $S$ is such a maximal sequence, then $p(S)$, i.e.\ $S$ with every bit switched, is
clearly also a maximal sequence, and between them $S$ and $p(S)$ contain every possible $n$-tuple
exactly once in a period.  We refer to such a pair of maximal sequences as a \emph{complementary
pair}.

If $n$ is odd then a simple construction involves the set of binary $n$-tuples of Hamming weight
less than $n/2$. That this set defines an Eulerian subgraph of the binary de Bruijn digraph
$B_2(n-1)$ was established by Sawada et al.\ \cite{Sawada11}. The size of the set is clearly
$2^{n-1}$ and hence it can be used to create a maximal period sequence.

However, for $n$ even, life is not quite so simple. No such sequence exists for $n=2$ and, for
$n=4$, $[11110010]$ is a unique example of a maximal sequence (unique up to reversal and switching
zeros and ones). Sequences for every $n\geq3$ can be derived using the inverse Lempel homomorphism,
as discussed --- using different terminology --- by Lempel \cite[Section IV.A]{Lempel70}. In fact,
as per \cite[Corollary 1]{Lempel70}, there is a 1-1 correspondence between even weight de Bruijn
sequences of span $n$ and complementary pairs of sequences with span $n+1$, and, of course, every
de Bruijn sequence of span greater than 1 has even weight.

These results were previously observed in \cite{Mitchell26c}.

\section{The span 2 case \texorpdfstring{($n=2$)}{(n=2)}}

\subsection{A sharper bound}

This simple case requires further examination.  As noted above, when $k=n=2$ the bound cannot be
met. In fact when $p$ has no fixed points and $n=2$ we can establish the following sharper bound.

\begin{lemma}  \label{lemma:PSSx_n2_f0}
Suppose $k\geq2$, $n=2$, $p$ is an involution on $K=\mathbb{Z}_k$ with no fixed points (and hence
$k$ is even), $k/2$ is odd, and $S$ is a $k$-ary span 2 PSS for $\bar{p}$ of period $m$.  Then
\[m\leq\frac{k^2}{2}-1.\]
\end{lemma}

\begin{proof}
Suppose the Lemma does not hold, i.e.\ there exists a $k$-ary sequence $S=(s_i)$ that is a $k$-ary
span 2 PSS for $\bar{p}$ of period $m=k^2/2$.  Let $t=k/2$, i.e.\ $m=2t^2$.  Let $R\subseteq K$,
$|R|=t$, be defined so that $R$ contains exactly one element from each orbit of $p$, i.e.\ so that
if $x\in R$ then $p(x)\notin R$, and vice versa.  Define the function
$\epsilon:K\rightarrow\{-1,+1\}$, so that $\epsilon(x)=+1$ if $x\in R$ and $\epsilon(x)=-1$ if
$x\in K-R$.  Also, let $\delta:K\times K\rightarrow\{-2,0,+2\}$ satisfy
$\delta(x,y)=\epsilon(x)-\epsilon(y)$.  Then it follows that
\[ \sum_{i=0}^{m-1}
\delta(s_i,s_{i+1})=\sum_{i=0}^{m-1}\epsilon(s_i)-\sum_{i=0}^{m-1}\epsilon(s_{i+1})=0. \]

Divide the $k^2$ pairs $(x,y)$, $x,y\in K$, into orbits under $\bar{p}$, where each orbit is of the
form $\{(x,y),(p(x),p(y))\}$.  Relative to the choice of $R$, these orbits fall into two
categories:
\begin{itemize}
\item \emph{Type I}: $\{(x,y),(p(x),p(y))\}$, where $x,y\in R$;
\item \emph{Type II}: $\{(x,p(y)),(p(x),y)\}$, where $x,y\in R$.
\end{itemize}
Since $|R|=|K-R|=t$, there are $t^2$ orbits of both types.

Suppose $0\leq i\leq m-1$.  Then if $(s_i,s_{i+1})$ is of Type I, then
$\epsilon(s_i)=\epsilon(s_{i+1})$ and hence $\delta(s_i,s_{i+1})=0$.  If, by contrast,
$(s_i,s_{i+1})$ is of Type II, then $\epsilon(s_i)\not= \epsilon(s_{i+1})$ and hence
$\delta(s_i,s_{i+1})=+2$ if $s_i\in R$, and $\delta(s_i,s_{i+1})=-2$ if $s_i\in K-R$.  That is,
since $\sum_{i=0}^{m-1} \delta(s_i,s_{i+1})=0$, there are equally many pairs $(s_i,s_{i+1})$ of
Type II such that $s_i\in R$ as there are such that $s_i\in K-R$.

Since $m=k^2/2$, $S$ contains an occurrence of precisely one pair from each orbit.
So, over the $m=2t^2$ pairs $(s_i,s_{i+1})$ ($0\leq i\leq m-1$), all $t^2$ orbits of both types are
represented. From the observation above, of the $t^2$ $(s_i,s_{i+1})$ pairs of Type II, $t^2/2$
have $s_i\in R$ and $t^2/2$ have $s_i\in K-R$.  Hence $t^2$ is even, and hence $t$ is even, giving
a contradiction.
\end{proof}

\begin{remark}
That is, in the special case where $k=2t$ for odd $t$, $f=0$ and $n=2$, the bound of
Lemma~\ref{lemma:PSSx_trivial_bound} cannot be met.
\end{remark}

\subsection{Constructions}  \label{subsection:n2_constructions}

\subsubsection{Preliminaries}

A $k$-ary de Bruijn sequence of span 2 corresponds to a directed Eulerian circuit in $B_k(1)$, i.e.
a closed path that visits every edge exactly once. This exists because $B_k(1)$ meets the criteria
to be Eulerian, i.e.\ is strongly connected and balanced, where strongly connected is equivalent to
the existence of a directed path between any two vertices, and balanced means that every vertex has
the same number of incoming and outgoing edges.

\begin{definition}
Suppose $k\geq2$ and $n\geq2$, $H$ is a subgraph of $B_k(n-1)$ and $p$ is an involution on $K$.
Then $H$ is said to have the *-property if:
\begin{itemize}
\item it is Eulerian; and
\item if $\mathbf{e}=(x_0,x_1,\dots,x_{n-1})$ is an edge in $H$ then
    $\bar{p}(\mathbf{e})=(p(x_0),p(x_1),\dots,p(x_{n-1}))$ is not an edge in $H$.
\end{itemize}
\end{definition}

\begin{remark}
If $H$ is a subgraph of $B_k(1)$ with the *-property then any Eulerian circuit in $H$, which must
exist because $H$ is Eulerian, will correspond to a $k$-ary pair-selecting sequence (PSS) of span 2
and of period equal to the number of edges in $H$.

So, to construct a $k$-ary pair-selecting sequence (PSS) of span 2 with period $m$, it is simply
necessary to construct a subgraph $H$ with the *-property with $m$ edges.
\end{remark}

\subsubsection{Three methods of construction}

We now give three methods of construction for subgraphs $H$ of $B_k(1)$ possessing the *-property.

\begin{construction}  \label{construction:n=2_t_even f=0}
Suppose $k>2$, $p$ is an involution on $K=\mathbb{Z}_k$ with no fixed points, and suppose $t=k/2$
is even.  Choose $R$ to contain one element from every orbit of $p$ over $K$, so that $K-R=p(R)$
and $|R|=|K-R|=t$. Define the following subgraphs of $B_k(1)$.
\begin{itemize}
\item Let $H_1$ be the complete directed subgraph on the vertices in $R$.  $H_1$ contains $t^2$
    edges (including loops).
\item Let $L$ be an Eulerian circuit of an isomorphic
    copy of $B_t(1)$ with vertex set $R$. Let $S=(s_i)$ be the corresponding span 2 window sequence of period $t^2$. Define the sequence $S'=(s'_i)$ over $K$ by
    $s'_{2i}=s_{2i}, s'_{2i+1}=p(s_{2i+1})$ for $i=0,1,\dots,t^2/2-1$.  Then, since $t$ is even, $S'$ has period
    $t^2$ and the set of edges $(s'_i,s'_{i+1})$, $i=0,\dots,t^2-1$, is a circuit $C$ of the
    complete bipartite digraph on vertex set $K$ with parts $R$ and
    $K-R$. It has $t^2$ edges.
\end{itemize}
Let $H$ be the union of the two subgraphs $H_1$ and $C$.
\end{construction}

\begin{theorem}  \label{theorem:n=2_t_even f=0}
$H$ as defined in Construction~\ref{construction:n=2_t_even f=0} is a subgraph of $B_k(1)$ with the
*-property containing $\frac{k^2}{2}$ edges.
\end{theorem}

\begin{proof}
First, observe that the two subgraphs are clearly edge-disjoint since the edges of $H_1$ and $C$
involve different subsets of vertices.  Thus $H$ contains $2t^2$ edges, as required.

Second, $H_1$ and $C$ share a vertex in $R$ so that, since each of the subgraphs is strongly
connected, their union $H$ is strongly connected.

Third, since each of $H_1$ and $C$ is balanced $H$ is balanced.

Finally, we need to show that if $(x,y)$ is an edge in $H$ then $(p(x),p(y))$ is not an edge in
$H$.  If $(x,y)\in H_1$ then $(p(x),p(y))$ involves a pair of vertices from $K-R$, and no such pair
occurs in  $H_1$ or $C$. If $(x,y)\in C$ then $(p(x),p(y))$ does not belong to $H_1$ and cannot
belong to $C$ because that would mean that the edge $(x,p(y))$ or the edge $(p(x),y)$, depending on
whether $x\in R$ or $x\in K-R$ would be repeated in $L$.
\end{proof}

\begin{corollary}  \label{corollary:n=2_t_even}
Suppose $k>2$, $p$ is an involution on $\mathbb{Z}_k$ with $f$ fixed points, and suppose
$t=(k-f)/2$ is even and non-zero. Then there is an order $2$  PSS over
$\mathbb{Z}_k$ of maximal period $\frac{k^2-f^2}{2}$ corresponding to a subgraph of $B_k(1)$ with
the *-property containing $\frac{k^2-f^2}{2}$ edges .
\end{corollary}
\begin{proof}
By Theorem~\ref{theorem:n=2_t_even f=0} and Lemma~\ref{lemma:reduce f} there exists such a PSS of
period $(k-f)^2/2+(k-f)f=(k^2-f^2)/2$ and so it is maximal.  Note that every element of
$R$ lies on an edge, so the requirement of Lemma~\ref{lemma:reduce f} is met.
\end{proof}

\begin{construction}  \label{construction:n=2_t_odd_f=0}
Suppose $k>2$, $p$ is an involution on $K=\mathbb{Z}_k$ with no fixed points ($f=0$), and suppose
$t=k/2$ is odd.  Choose $R$ to contain one element from every orbit of $p$ over $K$, and so
$|R|=|K-R|=t$. Choose $x_0\in R$. Define the following $t+1$ subgraphs of $B_k(1)$.
\begin{itemize}
\item By Theorem~\ref{theorem:n=2_t_even f=0} and Remark~\ref{remark:key} there is a subgraph $H_1$ with the *-property on vertex set $K-\{x_0,p(x_0)\}$ as $(k-2)/2$ is even.  $H_1$ contains $2(t-1)^2$
    edges of the form $(x,y)$, $(x,p(y))$ or $(p(x),y)$ where $x,y\in R-\{x_0\}$.
\item Let $H_{x_0}$ be the single loop $(x_0,x_0)$.
\item For $x \in R-\{x_0\}$ let $H_x$ be the subgraph with edges
    \[ (x,x_0),(x_0,x),(p(x),x_0),(x_0,p(x)).\]
    These $t-1$ connected subgraphs each contain $4$ edges.
\end{itemize}
Let $H$ be the union of the $t+1$ subgraphs $H_1$, $H_{x_0}$ and $H_x$, for every $x\in R-\{x_0\}$.
\end{construction}

\begin{theorem}  \label{theorem:n=2_t_odd_f=0}
$H$ as defined in Construction~\ref{construction:n=2_t_odd_f=0} is a subgraph of $B_k(1)$ with the
*-property containing $\frac{k^2}{2}-1$ edges.
\end{theorem}

\begin{proof}
First, observe that the subgraphs $H_1$, $H_{x_0}$ and $H_x$ for $x\in R-\{x_0\}$ are edge-disjoint since the edges involve
different subsets of vertices.  Thus $H$ contains
$2(t-1)^2+1+4(t-1) = 2t^2-1 = \frac{k^2}{2}-1$ edges, as required.

Second, $H_1$ contains ingoing and outgoing edges from every vertex in $R-\{x_0\}$.  Thus, since each
$H_x$, for $x\in R-\{x_0\}$  contains an incoming and outgoing edges to and from a vertex in $R-\{x_0\}$, and an incoming and outgoing edge to and from $x_0$ a vertex of $H_{x_0}$,  it follows that $H$ is strongly
connected as each of the constituent subgraphs are strongly connected.

Third, since each of the $t+1$ subgraphs are balanced
their union is balanced.

Finally, we need to show that if $(x,y)$ is an edge in $H$ then $(p(x),p(y))$ is not an edge in
$H$. If $(x,y)\in H_1$ then its image still lies on the vertex set of $H_1$, so:
\begin{itemize}
\item it is not in $H_1$, because $H_1$ has the *-property, and
\item it is not in any other part of $H$, because every other edge involves $x_0$, and $x_0$ is
    not a vertex of $H_1$.
\end{itemize} Also $(p(x_0),p(x_0))$ does not belong to $H$. Finally, if $(x,y)\in H_{x'}$ for
some $x'\in R-\{x_0\}$, then $(p(x),p(y))$ is one of $(p(x'),x_0)$ and $(x_0,p(x'))$, neither of
which occur in either $H_1$ or $H_{x_0}$.
\end{proof}

\begin{construction}  \label{construction:n=2_t_odd_f=1}
Suppose $k>2$, $p$ is an involution on $K=\mathbb{Z}_k$ with $1$ fixed point, and suppose
$t=(k-1)/2$ is odd. Let $g$ be the fixed point of $p$
and choose $R$ to contain one element from every orbit of $p$ over $K^*=K-\{g\}$, and so
$|R|=|K^*-R|=t$. Choose $x_0\in R$. Define the following $t+2$ subgraphs of $B_k(1)$.
\begin{itemize}
\item By Theorem~\ref{theorem:n=2_t_even f=0} and Remark~\ref{remark:key} there is a subgraph
    $H_1$ with the *-property on vertex set $K^*-\{x_0,p(x_0)\}$ as $(k-3)/2$ is even.  $H_1$
    contains $2(t-1)^2$ edges.
\item Let $H_2$ be the trilateral $(g,x_0),(x_0,p(x_0)),(p(x_0),g)$.  $H_2$ contains $3$ edges.
\item Let $H_{x_0}$ be the single loop $(x_0,x_0)$.
\item For $x \in R-\{x_0\}$ let $H_x$ be the subgraph with edges
    \[ (x,g),(g,x),(x,x_0),(x_0,x),(p(x),x_0),(x_0,p(x)). \]
    These $t-1$ connected subgraphs each contain $6$ edges.
\end{itemize}
Let $H$ be the union of the $t+2$ subgraphs $H_1$, $H_2$, $H_{x_0}$ and $H_x$, for every $x\in R-\{x_0\}$.
\end{construction}

\begin{remark}
If $t=1$ then $H_1$ is empty, but the construction still works with $H=H_2\cup H_{x_0}$.
\end{remark}

\begin{theorem}  \label{theorem:n=2_t_odd_f=1}
$H$ as defined in Construction~\ref{construction:n=2_t_odd_f=1} is a subgraph of $B_k(1)$ with the
*-property containing $\frac{k^2-1}{2}$ edges.
\end{theorem}

\begin{proof}
First, observe that all pairs of subgraphs are edge disjoint since the edges involve vertices from
different subsets. Thus $H$ contains $2(t-1)^2+3+1+6(t-1) = 2t^2+2t = \frac{k^2-1}{2}$ edges, as required.

Second, $H_1$ contains ingoing and outgoing edges from every vertex in $R-\{x_0\}$. Thus, since
each $H_x$, for $x\in R-\{x_0\}$  contains an incoming and outgoing edges to and from a vertex in
$R-\{x_0\}$, and an incoming and outgoing edge to and from $x_0$, a vertex of $H_2$ and of
$H_{x_0}$, it follows that $H$ is strongly connected as each of the constituent subgraphs are
strongly connected.

Third, since each of the $t+2$ subgraphs are balanced their union is balanced.

Finally, we need to show that if $(x,y)$ is an edge in $H$ then $(p(x),p(y))$ is not an edge in
$H$. If $(x,y)\in H_1$ then its image still lies on the vertex
set of $H_1$, so:
\begin{itemize}
\item it is not in $H_1$, because $H_1$ has the *-property, and
\item it is not in any other part of $H$, because every other edge involves $x_0$ or $g$, and
    $x_0$ and $g$ are not vertices of $H_1$.
\end{itemize}
If $(x,y)\in H_2$ then $(p(x),p(y))$ is the reverse of an edge of $H_2$ and does not
belong to $H$. Also, $(p(x_0),p(x_0))$ does not belong to $H$. Finally, if $(x,y)\in H_{x'}$ for
some $x'\in R-\{x_0\}$, then $(p(x),p(y))$ is an incoming or outgoing edge to $g$ from or to a
vertex in $K^*-R$ or one of $(p(x'),x_0)$ and $(x_0,p(x'))$, none of which occur in $H$.
\end{proof}

\begin{corollary}  \label{corollary:n=2_t_odd f>0}
Suppose $k>2$, $p$ is an involution on $\mathbb{Z}_k$ with $f>0$ fixed points, and suppose
$t=(k-f)/2$ is odd. Then there is an order $2$  PSS over $\mathbb{Z}_k$ of maximal period
$\frac{k^2-f^2}{2}$ corresponding to a subgraph of $B_k(1)$ with the *-property containing
$\frac{k^2-f^2}{2}$ edges .
\end{corollary}
\begin{proof}
By Theorem~\ref{theorem:n=2_t_odd_f=1}
and Lemma~\ref{lemma:reduce f} there exists such a PSS of period
$((k-f+1)^2-1)/2+(k-f)(f-1)=(k^2-f^2)/2$ and so it is maximal.  Note that every element
of $R$ lies on an edge, so the requirement of Lemma~\ref{lemma:reduce f} is met.
\end{proof}

\begin{remark}  \label{remark:n=2_t_odd special x}
If $S$, of period $k^2/2-1$, is a PSS of span $2$ with respect to an involution $p$ on
$\mathbb{Z}_k$ with $t=k/2$ odd, then $S$ and $\bar{p}(S)$ contain all $2$-tuples except two, which
are images of each other. As the corresponding subgraphs of $S$ and $\bar{p}(S)$ in $B_k(1)$ are
balanced so is the subgraph corresponding to these two $2$-tuples. By the argument of
Lemma~\ref{lemma:PSSx_n2_f0}, the missing orbit is of Type II, i.e.\ of the form
$\{(x,p(y)),(p(x),y)\}$, and balance then forces $y=x$. Necessarily there is thus an $x_0 \in
\mathbb{Z}_k$ such that these two $2$-tuples are $(x_0,p(x_0)),(p(x_0),x_0)$.
\end{remark}

\subsection{Consequences}

The above discussions lead to the following.

\begin{theorem}  \label{theorem:n2}
Suppose $k\geq2$, $n=2$, $p$ is an involution on $\mathbb{Z}_k$ with $f$ fixed points (and hence
$k-f$ is even), and $S$ is a $k$-ary span 2 PSS for $\bar{p}$ of period $m$. Then
\[m\leq
\begin{cases}
\frac{k^2}{2}-1 & \text{~if~$k/2$ is odd and $f=0$}\\
\frac{k^2-f^2}{2} & \text{~otherwise}
\end{cases}
\]
Moreover these bounds are tight.
\end{theorem}

\begin{proof}
The bounds follows from Lemmas~\ref{lemma:PSSx_trivial_bound} and \ref{lemma:PSSx_n2_f0}. The fact
that the bounds are tight follows from Corollary~\ref{corollary:n=2_t_even}, Theorem~\ref{theorem:n=2_t_odd_f=0} and
Corollary~\ref{corollary:n=2_t_odd f>0} when $k>2$. If $k=2$ and $f=0$ then the
sequence $[0]$ meets the bound; and if $k=f$ then the bound is $0$.
\end{proof}

\section{Higher spans (\texorpdfstring{$n>2$}{n>2})}  \label{section:n>2}

We now show how we can construct maximal-period PSSs for larger values of $n$ and all $k\geq2$.

\subsection{The \texorpdfstring{$f=0$}{f=0} case}

\begin{construction}  \label{construction:f0_n3+}
Suppose $n>2$ and $k=2t$, where $t>0$.  Let $K=\mathbb{Z}_k$, $p$ be an involution on $K$ with no
fixed points, and choose $R$ so that it contains one element of each orbit of $p$.  So
$|R|=|K-R|=t$.

Let $C$ be a maximal span $n$ PSS for the unique involution on $\mathbb{Z}_2$ with no fixed points,
i.e.\ that switches 0 and 1.  $C$ is thus a periodic sequence in $B_2(n-1)$ of period $2^{n-1}$.
Together with $C'$, obtained by inverting every bit in $C$, they form a perfect factor covering
every possible binary $n$-tuple. Since $n>2$ such a PSS exists by the discussion at the end of
Section~\ref{section:k2}; one simple way of constructing such a PSS is to apply the inverse Lempel
Homomorphism to a de Bruijn sequence of span $n-1$ (as described by Lempel \cite[Section
IV.A]{Lempel70}).
Now let $D$ be the set of $n$-tuples in $C$; $D$ defines a set of edges making up a sub-graph of
$B_2(n-1)$.  There are $2^{n-1}$ tuples in $D$.

Finally, define $E$ to be equal to the set of all $k$-ary $n$-tuples obtained by, for each
$n$-tuple in $D$, replacing its zeros with all possible arrangements of elements of $R$, and
simultaneously replacing its ones with all possible arrangements of elements of $K-R$.  We write
$H$ for the sub-graph of $B_k(n-1)$ with edge set $E$.
\end{construction}

\begin{theorem}  \label{theorem:f0_n3+}
Suppose $n>2$ and $k=2t$, where $t>0$.  Let $K=\mathbb{Z}_k$ and $p$ be an involution on $K$ with
no fixed points.  If $E$ and $H$ are constructed as defined in
Construction~\ref{construction:f0_n3+} from the maximal PSS $C$, then $|E|=\frac{k^n}{2}$ and $H$
has the *-property.
\end{theorem}

\begin{proof}
First define $\phi:\mathbb{Z}_k\rightarrow\mathbb{Z}_2$ as follows:
\[ \phi(x) =
\begin{cases}
0 \text{~if~}x\in R\\
1 \text{~if~}x\in K-R
\end{cases}
\]
Also, define $\bar{\phi}:(\mathbb{Z}_k)^n\rightarrow(\mathbb{Z}_2)^n$ such that:
\[ \bar{\phi}((b_0,b_1,\dots,b_{n-1}))=(\phi(b_0),\phi(b_1),\dots,\phi(b_{n-1})). \]
Then it follows immediately from the definition of $E$ that $\bar{\phi}(\mathbf{b})\in D$ if and
only if $\mathbf{b}\in E$.

From Construction~\ref{construction:f0_n3+}, $D$ contains $2^{n-1}$ tuples. For each such tuple,
each 0 or 1 can be replaced by $t$ possible symbols when creating $E$ since $|R|=|K-R|=t$, i.e.\
each $n$-tuple in $D$ gives rise to $t^n$ $n$-tuples in $E$.  The $n$-tuples generated by two
distinct $n$-tuples in $D$ must all be distinct, since they correspond to different patterns of
elements of $R$ and $K-R$.  Hence $E$ contains a total of $2^{n-1}t^n=k^n/2$ $n$-tuples.

If $\mathbf{b}=(b_0,b_1,\dots,b_{n-1})$ is an $n$-tuple in $E$ then $\bar{\phi}(\mathbf{b})\in D$.
Moreover $\bar{\phi}(\bar{p}(\mathbf{b}))=\bar{\phi}((p(b_0),p(b_1),\dots,p(b_{n-1})))$ cannot be
in $D$, since $\bar{\phi}((p(b_0),p(b_1),\dots,p(b_{n-1})))$ will equal $\bar{\phi}(\mathbf{b})$
with every 0 switched to a 1, and vice versa, and $D$ is the set of $n$-tuples derived from a PSS
for the involution on $\mathbb{Z}_2$ that switches 0 and 1.

Hence to establish the *-property it remains to show that $H$ is an Eulerian subgraph of
$B_k(n-1)$. By definition, $D$ defines an Eulerian subgraph of $B_2(n-1)$. Hence, for any vertex
$(a_1,a_2,\dots,a_{n-1})$ in $B_2(n-1)$ there are the same number of incoming and outgoing edges in
$D$.  This immediately implies that for any vertex $(b_1,b_2,\dots,b_{n-1})$ in $B_k(n-1)$ there
are the same number of incoming and outgoing edges in $E$.  That is, $H$ is a balanced subgraph.

Finally, we need to show that $H$ is strongly connected.  Suppose
$\mathbf{b}=(b_0,b_1,\dots,b_{n-1})$ and $\mathbf{c}=(c_0,c_1,\dots,c_{n-1})$ are two $n$-tuples in
$E$.  We show there is a directed path from $\mathbf{b}$ to $\mathbf{c}$ within $H$. First observe
that $\bar{\phi}(\mathbf{b})$ and $\bar{\phi}(\mathbf{c})$ are $n$-tuples in $D$ and hence they
both occur as $n$-tuples in the sequence $C$.  That is, there is a subsequence $S$ of $C$ of which
the first $n$ symbols equal $\bar{\phi}(\mathbf{b})$ and the final $n$ symbols equal
$\bar{\phi}(\mathbf{c})$.  If necessary, because $C$ is periodic, we can ensure that the
subsequence has length at least $2n$, so that there is no overlap between the first $n$ symbols and
the last.

Define a new sequence $T$ where $\bar{\phi}(T)=S$.  Choose the first $n$ elements of $T$ to equal
$\mathbf{b}$ and the final $n$ elements of $T$ to equal $\mathbf{c}$.  The remainder of $T$ can be
chosen arbitrarily subject to ensuring that each element of $T$ maps under $\phi$ to the
corresponding element of $S$.  It follows immediately that $T$ defines a directed path in $H$ from
$\mathbf{b}$ to $\mathbf{c}$.
\end{proof}

\begin{corollary}  \label{corollary:f0_n3+}
Suppose $n>2$ and $k\geq2$, and $p$ is an involution on $\mathbb{Z}_k$ with no fixed points (and
hence $k$ is even). Then there exists a $k$-ary span $n$ PSS for $\bar{p}$ of maximum period, i.e.
$k^n/2$.
\end{corollary}

\subsection{The \texorpdfstring{$f>0$}{f>0} case}

We show how the PSSs for involutions with no fixed points constructed above may be used to obtain a
PSS for an involution with $f>0$ fixed points. We begin with a construction and lemma.

\begin{construction} \label{construction:add one f}
Suppose $n>1$, $k\geq2$, and $p$ is an involution on $K=\mathbb{Z}_k$ with $f$ fixed points, and
$S^i=(s^i_j)$ is a $k$-ary span $i$ PSS for $\bar{p}$ (acting on $i$-tuples) of period
$(k^i-f^i)/2$, $i=1,\dots,n$. We can assume that, for each $i=2,3,\dots,n$, there exists an
$(i-1)$-tuple that occurs in both $S^i$ and $S^{i-1}$. To see this, choose the $S^i$ in turn for
$i=2,3,\dots,n$. Let $\mathbf{u}$ be an $(i-1)$-tuple occurring in $S^{i-1}$; it is not fixed by
$\bar{p}$, since $S^{i-1}$ is a PSS\@. Hence, for any $x\in K$, the $i$-tuple $(\mathbf{u},x)$ is
not fixed by $\bar{p}$ and so occurs in exactly one of $S^i$ and $\bar{p}(S^i)$, since $S^i$ has
maximal period. Replacing $S^i$ by $\bar{p}(S^i)$ if necessary (also a PSS with the same period),
we may assume that $(\mathbf{u},x)$ occurs in $S^i$, and hence so does $\mathbf{u}$.

Let $g$ be an element not belonging to $K$. Consider $i$ with  $1 \le i\le n$ and let
$a_0,a_1,\dots,a_{i-1}$ be non-negative integers such that $0\le a_0< a_1< \dots < a_{i-1}\le n-1$
and let $T^i=(t^i_j)$ be the sequence over $K'=K \cup \{g\}$ with $t^i_{hn+a_j}=s^i_{hi+j}$ for
$h\ge 0$ and $j=0,\dots,i-1$, and $t^i_j=g$ otherwise. If two such sequences contain the same
$n$-tuple then they are shifts of one another. Let $W^i$ be a collection of the sequences  $T^i$,
obtained in this way over the choices for $a_0,a_1, \dots, a_{i-1}$, whose members are distinct
with respect to taking shifts.  We observe that there is only one sequence $T^1$.

Further, for $i=2,3,\dots,n$, every sequence of $W^i$ shares an $(n-1)$-tuple with a sequence of
$W^{i-1}$. Indeed, in any sequence of $W^i$ the non-$g$ entries, read in order, are the successive
entries of $S^i$. So for every $j$ the sequence contains an $n$-tuple whose first entry is $s^i_j$,
and whose non-$g$ entries are $s^i_j,s^i_{j+1},\dots,s^i_{j+i-1}$. Choose $j$ so that
$(s^i_{j+1},\dots,s^i_{j+i-1})$ also occurs in $S^{i-1}$, which is possible by the choice made
above. Write this $n$-tuple as $(s^i_j,\mathbf{v})$. Then $(\mathbf{v},g)$ has $i-1$ non-$g$
entries, which form an $(i-1)$-tuple of $S^{i-1}$, so it is an $n$-tuple of a sequence in
$W^{i-1}$. The two sequences therefore share the $(n-1)$-tuple $\mathbf{v}$. By induction on $i$,
all the sequences in $W^1\cup\dots\cup W^n$ may be joined to obtain a sequence $T$.
\end{construction}

\begin{lemma}\label{lemma:add one f}
Suppose $n>1$, $k\geq2$, $p$ is an involution on $K=\mathbb{Z}_k$ with $f$ fixed points, and
$S^i=(s^i_j)$ is a $k$-ary span $i$ PSS for $\bar{p}$ (acting on $i$-tuples) of period
$(k^i-f^i)/2$, $i=1,\dots,n$.

Then there exists a $(k+1)$-ary span $n$ PSS of period $((k+1)^n-(f+1)^n)/2$ for $\bar{p'}$ where $p'$ is an involution of $\mathbb{Z}_{k+1}$ with $f+1$ fixed points.
\end{lemma}

\begin{proof}
Let $g$ and $T$ be as in Construction~\ref{construction:add one f}.  Consider the involution $p''$
of $K'=K \cup \{g\}$ that fixes $g$ and acts as $p$ does otherwise. Then $p''$ has $f+1$ fixed
points. For $i=1,\dots,n$ each sequence of $W^i$  is a window sequence  as each $S^i$ is, and the
sequences of $W^i$ are edge-disjoint as not one is a shift of another. The sequences of $W^i$
contain, using one period of each, the ${n \choose i} (k^i-f^i)/2$ $n$-tuples obtained from the
$(k^i-f^i)/2$ $i$-tuples in one period of $S^i$, placing the terms of each, in order, at the ${n
\choose i} $ choices for $i$ positions $a_0,\dots,a_{i-1}$ in an $n$-tuple and placing $g$ in the
remaining places. A sequence of $W^i$ and a sequence of $W^j$, $j \not= i$, are edge-disjoint
because an edge of the first contains $n-i$ elements equal to $g$ and an edge of the second
contains $n-j$.   Thus  any $n$-tuple occurring in $T$ occurs only once and, $T$ has period
$\sum_{i=1}^n {n \choose i} (k^i-f^i)/2 =((k+1)^n-(f+1)^n)/2$. Further, as each $S^i$ is a PSS, the
image under $\overline{p''}$ of any $n$-tuple occurring in $T$ does not occur in $T$. Thus $T$ is a
PSS. The result follows by Remark~\ref{remark:key}.
\end{proof}

Because there doesn't exist a PSS of order 2 and period $k^2/2$ for an involution $p$ with no fixed
points when $k/2$ is odd we need the following extension of Construction~\ref{construction:add one
f}.

\begin{construction} \label{construction:add one f=0}
Suppose $n>2$, $k\geq2$, $p$ is an involution on $K=\mathbb{Z}_k$ with no fixed point.
For $i=1$ and $i=3,\dots,n$ let $S^i=(s^i_j)$ be a $k$-ary span $i$ PSS for $\bar{p}$ (acting on
$i$-tuples) of period $k^i/2$, and let $S^2=(s^2_i)$ be $k$-ary span $2$ PSS for $\bar{p}$ (acting
on 2-tuples) of period $k^2/2-1$ with special vertex $x_0$ as described in
Remark~\ref{remark:n=2_t_odd special x}. Since $S^2$ and $\bar{p}(S^2)$ contain every element of
$K$, as in Construction~\ref{construction:add one f} we ensure that, for each $i=2, \dots,n$, there
is an $(i-1)$-tuple shared by $S^i$ and $S^{i-1}$.  Let $g$ be an element not belonging to $K$.
Consider $i$ with  $2 \le i\le n$ and let $a_0,a_1,\dots,a_{i-1}$ be non-negative integers such
that $0\le a_0< a_1< \dots < a_{i-1}\le n-1$ and let $T^i=(t^i_j)$ be the sequence over $K'=K \cup
\{g\}$ with $t^i_{hn+a_j}=s^i_{hi+j}$ for $h\ge 0$ and $j=0,\dots,i-1$, and $t^i_j=g$ otherwise.
Let $W^i$ be a collection of the sequences $T^i$, obtained in this way over the choices for
$a_0,a_1, \dots, a_{i-1}$, whose members are distinct with respect to taking shifts.

Let $0\le i<(n-2)/2$. Put $T^2(i)=[x_0g^ip(x_0)g^{n-2-i}]$. If $n$ is even put
$T^e=[x_0g^{(n-2)/2}p(x_0)g^{n-1}]$.  If $n$ is odd let $W^{2*}=W^2 \cup \{T^2(i), 0\le
i<(n-2)/2\}$, and if $n$ is even let $W^{2*}=W^2 \cup \{T^2(i), 0\le i<(n-2)/2\} \cup \{T^e\}$.

For $x$ contained in $S^1$ put $T^1(x)=[xg^{n-1}]$. Each $T^1(x)$ contains the $(n-1)$-tuple
$g^{n-1}$ and so some or all of these sequences may be joined. If $n$ is odd let $T^1$ be the join
of all such $T^1(x)$. If $n$ is even let $T^1$ be the join of those such $T^1(x)$ with $x$ not
$x_0$ nor $p(x_0)$. Put $W^1=\{T^1\}$.

For $i=3,\dots,n$, every sequence of $W^i$ shares an $(n-1)$-tuple with a sequence of $W^{i-1}$,
exactly as in Construction~\ref{construction:add one f}. When $n$ is even and $t\geq3$, we choose
the element shared by $S^2$ and $S^1$ to be some $y\in S^1$ with $y\notin\{x_0,p(x_0)\}$. This is
possible because $(y,y)$ occurs in $S^2$ or in $\bar{p}(S^2)$, and $\bar{p}(S^2)$ has the same
special vertex. The same argument then shows that every sequence of $W^2$ shares an $(n-1)$-tuple
with $T^1$.

The additional sequences are joined as follows. Let $z$ be whichever of $x_0$ and $p(x_0)$ lies in
$S^1$.
\begin{itemize}
\item $T^2(i)$ contains the $(n-1)$-tuples $(g^{n-2-i},x_0,g^i)$ and $(g^i,p(x_0),g^{n-2-i})$.
    If $n$ is odd, one of these, followed by $g$, is an $n$-tuple of $T^1(z)$. If $n$ is even,
    the first, followed by $g$, is an $n$-tuple of $T^e$, since $n-2-i\geq n/2$.
\item If $n$ is even, $T^e$ contains the $(n-1)$-tuple $g^{n-1}$, which it shares with $T^1$.
\item If $t=1$ (and so $k=2$), $T^1$ is empty. In this case every sequence of $W^2$ contains,
    for some $d$ with $1\leq d\leq n-1$, the $n$-tuples $(x_0,g^{d-1},x_0,g^{n-1-d})$ and
    $(g^{n-1-d},x_0,g^{d-1},x_0)$. If $d-1\geq n/2$, the last $n-1$ entries of the first,
    followed by $g$, give an $n$-tuple of $T^e$. Otherwise $n-d\geq n/2$, and $g$ followed by
    the first $n-1$ entries of the second gives an $n$-tuple of $T^e$.
\end{itemize}
It follows that all the sequences in $W^1\cup W^{2*}\cup W^3\cup\dots\cup W^n$ may be joined to
obtain a sequence $T$.
\end{construction}

\begin{lemma}\label{lemma:add one f=0}
Suppose $n>2$, $k\geq2$, $k=2t$ with $t$ odd, $p$ is an involution on $K=\mathbb{Z}_k$ with no
fixed points, and $S^i=(s^i_j)$ is a $k$-ary span $i$ PSS for $\bar{p}$ (acting on $i$-tuples) of
maximum period $k^i/2$, for $i=1$ and $i=3,4,\dots,n$, and, for $i=2$, maximum period $k^2/2-1$
where $S^2$ has special vertex $x_0$ as in Remark~\ref{remark:n=2_t_odd special x}. Then there
exists a $(k+1)$-ary span $n$ PSS of period $((k+1)^n-1)/2$ for $\overline{p'}$ where $p'$ is an
involution of $\mathbb{Z}_{k+1}$ with $1$ fixed point.
\end{lemma}

\begin{proof}
Let $g$ and $T$ be as in Construction~\ref{construction:add one f=0}. Consider the involution $p''$
of $K'=K \cup \{g\}$ that fixes $g$ and acts as $p$ does otherwise. Then $p''$ has $1$ fixed point.
For $i=2,\dots,n$ each sequence of $W^i$ is a window sequence  as each $S^i$ is, and the sequences
of $W^i$ are edge-disjoint as not one is a shift of another. The sequences of $W^i$ contain, using
one period of each, the ${n \choose i} k^i/2$ $n$-tuples obtained from the $k^i/2$ $i$-tuples in
one period of $S^i$, placing the terms of each, in order, at the ${n \choose i} $ choices for $i$
positions $a_0,\dots,a_{i-1}$ in an $n$-tuple and placing $g$ in the remaining places, and so is an
$n$-window sequence. A sequence of $W^i$ and a sequence of $W^j$, $i \not= j$, are edge-disjoint
because an edge of the first contains $n-i$ elements equal to $g$ and an edge of the second
contains $n-j$. The $n$-tuples in one period of each $T^i$ are distinct. Further, as each $S^i$ is
a PSS, the image under $\overline{p''}$ of any $n$-tuple occurring in a sequence of $\cup_{i=2}^n
W^i$ does not occur in $\cup_{i=2}^n W^i$. For $i\not=j$, $T^2(i)$ and $T^2(j)$ contain distinct
$n$-tuples and, for $i=j$ also, so do $T^2(i)$ and $\bar{p}(T^2(j))$.  The $n$-tuples contained in
one period of $T^e$ are distinct and distinct from those contained in $\overline{p''}(T^e)$ and,
for $0\le i<(n-2)/2$, those contained in $T^2(i)$ and $\overline{p''}(T^2(i))$. Moreover sequences
$T^2(i)$, $\overline{p''}(T^2(i))$, $T^e$ and $\overline{p''}(T^e)$ are edge disjoint from the
sequences in $W^2$ because $S^2$ does not contain the $2$-tuples $(x_0,p(x_0)),(p(x_0),x_0)$
(Remark~\ref{remark:n=2_t_odd special x}). If $n$ is odd then $W^{2*}$ contains ${n \choose
2}(k^2/2-1)+n(n-1)/2={n \choose 2}k^2/2$ $n$-tuples. If $n$ is even then $W^{2*}$ contains ${n
\choose 2}(k^2/2-1)+n(n-2)/2 +3n/2={n \choose 2}k^2/2+n$ $n$-tuples. The $n$-tuples contained in
one period of $T^1$ are distinct and distinct from those contained in $T^e$ and those contained in
$\overline{p''}(T^e)$. If $n$ is odd then $T^1$ contains $nk/2$ $n$-tuples. If $n$ is even then
$T^1$ contains $n(k-2)/2=nk/2-n$ $n$-tuples.

Thus any $n$-tuple occurring in $T$ occurs only once in a period and $T$ has period $\sum_{i=1}^n
{n \choose i} k^i/2 =((k+1)^n-1)/2$ if $n$ is odd, and $\sum_{i=3}^n {n \choose i} k^i/2 +{n
\choose 2}k^2/2+n+k/2-n=((k+1)^n-1)/2$ if $n$ is even.  Also, the image under $\overline{p''}$ of
any $n$-tuple occurring in $T$ does not occur in $T$. Hence $T$ is a PSS. The result follows,
noting Remark~\ref{remark:key}.
\end{proof}

We can now establish the main result. Fix $n\geq2$. We show by induction on $f\geq0$ that, for
every $t\geq1$ and every involution $p$ on $\mathbb{Z}_{2t+f}$ with $f$ fixed points, there is a
PSS for $\bar{p}$ of span $i$ and maximum period for every $i=1,2,\dots,n$. Here the maximum period
for $i=2$, $f=0$ and $t$ odd is $k^2/2-1$, by Lemma~\ref{lemma:PSSx_n2_f0}. For $f=0$:
\begin{itemize}
\item span 1 is trivial (take the $t$ elements of $R$);
\item span 2 is given by Corollary~\ref{corollary:n=2_t_even} and
    Theorem~\ref{theorem:n=2_t_odd_f=0};
\item span $i\geq3$ is given by Corollary~\ref{corollary:f0_n3+}.
\end{itemize}
Suppose the claim holds for $f$. If $f\geq1$, or if $f=0$ and $t$ is even, apply
Lemma~\ref{lemma:add one f} with $n$ replaced by each of $2,3,\dots,n$. If $f=0$ and $t$ is odd,
apply Lemma~\ref{lemma:add one f=0} with $n$ replaced by each of $3,4,\dots,n$, and use
Corollary~\ref{corollary:n=2_t_odd f>0} for span 2. Span 1 is again trivial. This gives the claim
for $f+1$. Combining this with the upper bounds of Lemmas~\ref{lemma:PSSx_trivial_bound}
and~\ref{lemma:PSSx_n2_f0} gives the following key result.

\begin{theorem}  \label{theorem:n3+}
Suppose $k\geq2$, $n\geq2$, $p$ is an involution on $\mathbb{Z}_k$ with $f$ fixed points (and hence
$k-f$ is even), and $S$ is a $k$-ary span $n$ PSS for $\bar{p}$ of period $m$. Then
\[m\leq
\begin{cases}
\frac{k^n}{2}-1 & \text{~if~$n=2$, $k/2$ is odd and $f=0$}\\
\frac{k^n-f^n}{2} & \text{~otherwise}
\end{cases}
\]
Moreover these bounds are tight by construction (if $f=k$ the bound is 0 and is trivially met).
\end{theorem}

\section{Conclusions}

In this paper we studied Pair-Selecting Sequences, a natural generalisation of negative avoiding,
orientable, and negative orientable sequences, and established a simple general upper bound on the
period of any such sequence. For the special case where the underlying pair-selection rule derives
from an involution on the alphabet itself, we showed that, perhaps surprisingly, this bound is not
always tight: when $n = 2$, the involution has no fixed points, and $k/2$ is odd, no PSS can meet
the bound. We gave explicit constructions establishing that the bound is always met in every other
case.

The constructions we have given establish existence via Eulerian circuits but don't give an
efficient algorithm for generating a maximum-period PSS directly, which would be useful for
practical applications such as feedback shift register design.  This remains an area for possible
future research.

\section*{Acknowledgements}

We would like to acknowledge the assistance of V\'{a}clav Rozho\u{n}, Robert Samal and Adri\'{a}n
Z\'{a}me\u{c}n\'{i}k who wrote to us in June 2026 sending us outputs of the AI system bolzano
(\url{https://bolzano.app/}). These outputs contained Lemma~\ref{lemma:PSSx_n2_f0}, although we
have rewritten the proof, and also some ideas which contributed to the development of the
constructions in Section~\ref{subsection:n2_constructions}. However, all the writing is ours, and
the remainder of the paper is based on our work.  We must also acknowledge the use of the Claude
LLM\footnote{\url{https://claude.ai/}} for proof-reading and checking.


\providecommand{\bysame}{\leavevmode\hbox to3em{\hrulefill}\thinspace}
\providecommand{\MR}{\relax\ifhmode\unskip\space\fi MR }
\providecommand{\MRhref}[2]{%
  \href{http://www.ams.org/mathscinet-getitem?mr=#1}{#2}
} \providecommand{\href}[2]{#2}

\end{document}